\documentclass[11pt,twoside]{article}
\usepackage[T2A]{fontenc}
\def\lemmaname{\CYRL\cyre\cyrm\cyrm\cyra}
\def\theoremname{\CYRT\cyre\cyro\cyrr\cyre\cyrm\cyra}
\def\propositionname{\CYRP\cyrr\cyre\cyrd\cyrl\cyro\cyrzh\cyre\cyrn\cyri\cyre}
\def\statementname{\CYRU\cyrt\cyrv\cyre\cyrr\cyrzh\cyrd\cyre\cyrn\cyri\cyre}
\def\corollaryname{\CYRS\cyrl\cyre\cyrd\cyrs\cyrt\cyrv\cyri\cyre}
\def\assumptionname{\CYRP\cyrr\cyre\cyrd\cyrp\cyro\cyrl\cyro\cyrzh\cyre\cyrn\cyri\cyre}
\def\definitionname{\CYRO\cyrp\cyrr\cyre\cyrd\cyre\cyrl\cyre\cyrn\cyri\cyre}
\def\remarkname{\CYRZ\cyra\cyrm\cyre\cyrch\cyra\cyrn\cyri\cyre}
\def\examplename{\CYRP\cyrr\cyri\cyrm\cyre\cyrr}
\def\conditionname{\CYRU\cyrs\cyrl\cyro\cyrv\cyri\cyre}
\def\taskname{\CYRZ\cyra\cyrd\cyra\cyrch\cyra}

\def\keywordsname{\CYRK\cyrl\cyryu\cyrch\cyre\cyrv\cyrery\cyre\ \cyrs\cyrl\cyro\cyrv\cyra}
\newtoks\authornoconflict\authornoconflict{\CYRA\cyrv\cyrt\cyro\cyrr\ \cyrd\cyra\cyrn\cyrn\cyro\cyrishrt\ \cyrr\cyra\cyrb\cyro\cyrt\cyrery\ \cyrz\cyra\cyrya\cyrv\cyrl\cyrya\cyre\cyrt, \cyrch\cyrt\cyro\ \cyru\ \cyrn\cyre\cyrg\cyro\ \cyrn\cyre\cyrt\ \cyrk\cyro\cyrn\cyrf\cyrl\cyri\cyrk\cyrt\cyra\ \cyri\cyrn\cyrt\cyre\cyrr\cyre\cyrs\cyro\cyrv.}
\newtoks\authorsnoconflict\authorsnoconflict{\CYRA\cyrv\cyrt\cyro\cyrr\cyrery\ \cyrd\cyra\cyrn\cyrn\cyro\cyrishrt\ \cyrr\cyra\cyrb\cyro\cyrt\cyrery\ \cyrz\cyra\cyrya\cyrv\cyrl\cyrya\cyryu\cyrt, \cyrch\cyrt\cyro\ \cyru\ \cyrn\cyri\cyrh\ \cyrn\cyre\cyrt\ \cyrk\cyro\cyrn\cyrf\cyrl\cyri\cyrk\cyrt\cyra\ \cyri\cyrn\cyrt\cyre\cyrr\cyre\cyrs\cyro\cyrv.}

\usepackage[english,russian]{babel}

\usepackage{amssymb,amscd,mathrsfs,euscript}
\usepackage{amsthm}
\usepackage[intlimits]{amsmath}
\usepackage{bm}
\usepackage{bbm}
\usepackage{dsfont}
\usepackage{graphicx}
\usepackage{fancyhdr}
\usepackage{nccmath}
\usepackage{caption2}
\usepackage[noadjust, space]{cite}

\makeatletter
\allowdisplaybreaks

\DeclareRobustCommand\!{\tmspace-{3.0mu}{.16667em}}

\newdimen\tmpdimfontA\newdimen\tmpdimfontB\newdimen\tmpdimfontC\def\CorrectSpaces{\tmpdimfontA=\fontdimen2\font\tmpdimfontB=\fontdimen3\font\tmpdimfontC=\fontdimen4\font\fontdimen2\font=1.35\tmpdimfontA\fontdimen3\font=.55\tmpdimfontA\fontdimen4\font=.25\tmpdimfontA}
\bfseries\upshape\CorrectSpaces\itshape\CorrectSpaces\mdseries\upshape\CorrectSpaces\itshape\CorrectSpaces\normalfont

\newcounter{chapter}

\newbox\part@box\newdimen\tmpdimA
\def\part#1{\setbox0\vbox{\large\bfseries\selectfont\hbox{\MakeUppercase{#1}}}\tmpdimA=\textwidth\advance\tmpdimA by-\wd0\divide\tmpdimA by2\advance\tmpdimA by-3pt\setbox\part@box\vbox{\hbox to\textwidth{\rule[1.87mm]{\tmpdimA}{0.4pt}\hspace{-\tmpdimA}\rule[0.8mm]{\tmpdimA}{0.4pt}\hfill\parbox{\wd0}{\large\bfseries\selectfont\leftskip-0ptplus1fill\rightskip=-0ptplus1fill\parindent0pt\let\\\break\MakeUppercase{#1}}\hfill\rule[1.87mm]{\tmpdimA}{0.4pt}\hspace{-\tmpdimA}\rule[0.8mm]{\tmpdimA}{0.4pt}}}}

\newtoks\title@titleRUS\newtoks\title@titleENG\def\title#1#2{\title@titleRUS{#1}\title@titleENG{#2}}

\newcounter{author}\newtoks\author@IOFrus\newtoks\author@IOFeng\newtoks\authors@titleRUS\newtoks\authors@titleENG\newtoks\authors@addrRUS\newtoks\authors@addrENG\newtoks\authors@addrRUStemp\newtoks\authors@addrENGtemp\newtoks\no@conflictRUS\newtoks\no@conflictENG
\def\author#1#2#3#4#5#6#7#8{\stepcounter{author}\author@IOFrus{#1}\author@IOFeng{#2}\ifcase\c@author\or\authors@titleRUS=\author@IOFrus\authors@titleENG=\author@IOFeng\no@conflictRUS=\authornoconflict\no@conflictENG={The author declares no conflicts of interest.}\authors@addrRUS{\H@@footnotetext{#3\degree{#5}\ORCID{#7}\email{#8}.}}\authors@addrENG{\H@@footnotetext{#4; #6; \ORCID{#7}; \email{#8}.}}\authors@addrRUStemp{\H@@footnotetext{\lllap{1}#3\degree{#5}\ORCID{#7}\email{#8}.}}\authors@addrENGtemp{\H@@footnotetext{\lllap{1}#4; #6; \ORCID{#7}; \email{#8}.}}\or\expandafter\authors@titleRUS\expandafter{\the\authors@titleRUS$^{\text{1}}$}\expandafter\authors@titleENG\expandafter{\the\authors@titleENG$^{\text{1}}$}\expandafter\expandafter\expandafter\authors@titleRUS\expandafter\expandafter\expandafter{\expandafter\the\expandafter\authors@titleRUS\expandafter,\expandafter\ \the\author@IOFrus}\expandafter\expandafter\expandafter\authors@titleRUS\expandafter\expandafter\expandafter{\expandafter\the\expandafter\authors@titleRUS\expandafter$\expandafter^\expandafter{\expandafter\text\expandafter{\the\c@author}}$}\expandafter\expandafter\expandafter\authors@titleENG\expandafter\expandafter\expandafter{\expandafter\the\expandafter\authors@titleENG\expandafter,\expandafter\ \the\author@IOFeng}\expandafter\expandafter\expandafter\authors@titleENG\expandafter\expandafter\expandafter{\expandafter\the\expandafter\authors@titleENG\expandafter$\expandafter^\expandafter{\expandafter\text\expandafter{\the\c@author}}$}\expandafter\expandafter\expandafter\authors@addrRUS\expandafter\expandafter\expandafter{\expandafter\the\expandafter\authors@addrRUStemp\expandafter\H@@footnotetext\expandafter{\expandafter\lllap\expandafter{\the\c@author}#3\degree{#5}\ORCID{#7}\email{#8}.}}\expandafter\expandafter\expandafter\authors@addrENG\expandafter\expandafter\expandafter{\expandafter\the\expandafter\authors@addrENGtemp\expandafter\H@@footnotetext\expandafter{\expandafter\lllap\expandafter{\the\c@author}#4; #6; \ORCID{#7}; \email{#8}.}}\no@conflictRUS=\authorsnoconflict\no@conflictENG={The authors declare no conflicts of interest.}\else\expandafter\expandafter\expandafter\authors@titleRUS\expandafter\expandafter\expandafter{\expandafter\the\expandafter\authors@titleRUS\expandafter,\expandafter\ \the\author@IOFrus}\expandafter\expandafter\expandafter\authors@titleRUS\expandafter\expandafter\expandafter{\expandafter\the\expandafter\authors@titleRUS\expandafter$\expandafter^\expandafter{\expandafter\text\expandafter{\the\c@author}}$}\expandafter\expandafter\expandafter\authors@titleENG\expandafter\expandafter\expandafter{\expandafter\the\expandafter\authors@titleENG\expandafter,\expandafter\ \the\author@IOFeng}\expandafter\expandafter\expandafter\authors@titleENG\expandafter\expandafter\expandafter{\expandafter\the\expandafter\authors@titleENG\expandafter$\expandafter^\expandafter{\expandafter\text\expandafter{\the\c@author}}$}\expandafter\expandafter\expandafter\authors@addrRUS\expandafter\expandafter\expandafter{\expandafter\the\expandafter\authors@addrRUS\expandafter\H@@footnotetext\expandafter{\expandafter\lllap\expandafter{\the\c@author}#3\degree{#5}\ORCID{#7}\email{#8}.}}\expandafter\expandafter\expandafter\authors@addrENG\expandafter\expandafter\expandafter{\expandafter\the\expandafter\authors@addrENG\expandafter\H@@footnotetext\expandafter{\expandafter\lllap\expandafter{\the\c@author}#4; #6; \ORCID{#7}; \email{#8}.}}\fi}%
\def\email#1{\ifx&#1&\else; \url{#1}\fi}%
\def\ORCID#1{\ifx&#1&\else; \mbox{ORCID}:~\href{https://orcid.org/#1}{#1}\fi}%
\def\degree#1{\ifx&#1&\else; #1\fi}%
\def\lllap#1{\hbox to 0pt{\hss\textsuperscript{#1}\kern1pt}}%
\def\@makefntext#1{\noindent#1}%

\long\def\abstract#1#2{\long\gdef\abstract@RUS{#1}\long\gdef\abstract@ENG{#2}}
   
\newtoks\key@wordsRUS\newtoks\key@wordsENG\def\keywords#1#2{\key@wordsRUS{#1}\key@wordsENG{#2}}

\newtoks\sent@A\newtoks\sent@B\newtoks\sent@C\def\sent#1#2#3{\sent@A{#1}\sent@B{#2}\sent@C{#3}}

\newif\iffunding@exists\funding@existsfalse\newtoks\funding@RUS\newtoks\funding@ENG\def\funding#1#2{\global\funding@existstrue\funding@RUS{#1}\funding@ENG{#2}}

\long\def\maketitle{\copy\part@box\vskip3.5mm\noindent{\footnotesize\sl }\vskip1.5mm%
{\centering\baselineskip=6.0mm\Large\textbf{\expandafter\MakeUppercase\expandafter{\the\title@titleRUS}}\par}%
\iffunding@exists\expandafter\expandafter\expandafter\authors@addrRUS\expandafter\expandafter\expandafter{\expandafter\the\expandafter\authors@addrRUS\expandafter\H@@footnotetext\expandafter{\the\funding@RUS}}\expandafter\expandafter\expandafter\authors@addrENG\expandafter\expandafter\expandafter{\expandafter\the\expandafter\authors@addrENG\expandafter\H@@footnotetext\expandafter{\the\funding@ENG}}\fi\vskip20pt{\centering\large\bfseries\the\authors@titleRUS\par}\vskip2.4mm{\small\leftskip=10mm\rightskip=10mm\parindent=0pt\parskip=5pt\abstract@RUS\par}\vskip3.0mm{\small\leftskip=10mm\rightskip=10mm\parindent=0pt{\itshape\keywordsname}: \the\key@wordsRUS\par}{\def\@thefnmark{}\the\authors@addrRUS}\vskip10pt}

\def\nostepcounter#1{\begingroup\let\@elt\@stpelt\csname cl@#1\endcsname\endgroup}
\counterwithin{section}{chapter}
\def\thesection{\arabic{section}}
\def\section{\removelastskip\vskip12pt plus 1pt minus 1pt\secdef\@section\@ssection}
\def\@section{\@ifnextchar[\@@@section\@@section}\def\@@section#1{\@section[#1]{#1}}%
\def\@@@section[#1]#2{\refstepcounter{section}\pdfbookmark[2]{\thesection. #1}{Section\thesection_\thepage}{\centering\normalfont\normalsize\MakeUppercase{\thesection. #2}\par}\penalty10000\vskip 6pt\penalty10000}
\def\@ssection{\@ifnextchar[\@@@ssection\@@ssection}\def\@@ssection#1{\@ssection[#1]{#1}}%
\def\@@@ssection[#1]#2{\refstepcounter{Item}\nostepcounter{section}\pdfbookmark[2]{#2}{SectionA\theItem_\thepage}{\centering\normalfont\normalsize\MakeUppercase{#2}\par}\penalty10000\vskip 6pt\penalty10000}%

\counterwithin{subsection}{section}\def\thesubsection{\arabic{section}.\arabic{subsection}}
\def\subsection{\ifdim\lastskip=6pt\else\removelastskip\vskip12pt plus 1pt minus 1pt\fi\secdef\@subsection\@ssubsection}%
\def\@subsection{\@ifnextchar[\@@@subsection\@@subsection}\def\@@subsection#1{\@subsection[#1]{#1}}%
\def\@@@subsection[#1]#2{\refstepcounter{subsection}\pdfbookmark[3]{\thesubsection. #1}{Subsection\thesubsection_\thepage}{\centering\footnotesize\MakeUppercase{\thesubsection. #2}\par}\penalty10000\vskip6pt\penalty10000}%
\def\@ssubsection{\@ifnextchar[\@@@ssubsection\@@ssubsection}\def\@@ssubsection#1{\@ssubsection[#1]{#1}}%
\def\@@@ssubsection[#1]#2{\refstepcounter{Item}\pdfbookmark[3]{#2}{SubsectionA\theItem_\thepage}{\centering\footnotesize\MakeUppercase{#2}\par}\penalty10000\vskip6pt\penalty10000}%

\newenvironment{englishreferences}{\begin{center}{\uppercase{References}}\end{center}\bgroup}{\egroup}

\usepackage[paperwidth=205mm,paperheight=285mm,includehead,includefoot,inner=20mm,outer=20mm,top=16mm,bottom=16mm,headsep=6.6mm,headheight=5.0mm,footskip=12mm]{geometry}

\newcounter{refco}[chapter]
\def\setleftskip#1{\setbox0\hbox{#1.\kern5pt}\leftskip\wd0}
\newtoks\lit@label\newtoks\lit@rus\newtoks\lit@eng\def\lit@doi#1{DOI: \href{http://doi.org/#1}{\nolinkurl{#1}}.}
\def\lit#1{\lit@label{#1}\ruslit}\def\ruslit{\@ifnextchar[\@ruslit\@@ruslit}\def\@ruslit[#1]#2{\lit@rus{#2~--- \lit@doi{#1}}\englit}\def\@@ruslit#1{\lit@rus{#1}\englit}\def\englit{\@ifnextchar[\@englit\@@englit}\def\@englit[#1]#2{\lit@eng{#2 \lit@doi{#1}}\putlit}\def\@@englit#1{\lit@eng{#1}\putlit}
\def\clearlit{\lit@label{}\lit@rus{}\lit@eng{}}
\def\putruslit{\bibitem{\the\lit@label}{\the\lit@rus}\clearlit}
\def\putenglit{\refstepcounter{refco}\hypertarget{cite.\the\lit@label}{}\noindent\hbox to0pt{\hss\arabic{refco}.\kern5pt}\the\lit@eng\par\if@filesw\immediate\write\@auxout{\string\bibcite{\the\lit@label}{\the\c@refco}}\fi\clearlit}
\NewDocumentEnvironment{references}{+b}{\long\gdef\foo{#1}}{\newpage\small\setleftskip{00}\begin{otherlanguage}{english}\frenchspacing\begin{englishreferences}\nopagebreak\let\putlit\putenglit\foo\end{englishreferences}\end{otherlanguage}\aftergroup\enddocument}

\newdimen\thmskip\thmskip0pt
\def\thmnoteopen{\normalfont(}\def\thmnoteclose{)}
\newtheoremstyle{theorem}{\thmskip}{\thmskip}{\itshape}{\parindent}{\bfseries}{.}{0.5em}{\thmname{#1}\thmnumber{\@ifnotempty{#1}{ }\@upn{#2}}\thmnote{ \thmnoteopen #3\thmnoteclose}}\theoremstyle{theorem}
\newtheorem{theorem}{\theoremname}[chapter]

\newtheorem*{theorem*}{\theoremname}

\newtheorem*{lemma*}{\lemmaname}
\newtheorem{proposition}{\propositionname}[chapter] 

\newtheorem*{proposition*}{\propositionname}

\newtheorem*{statement*}{\statementname}
\newtheorem{corollary}{\corollaryname}[chapter] 

\newtheorem*{corollary*}{\corollaryname}

\newtheorem*{assumption*}{\assumptionname}

\newtheoremstyle{definition}{\thmskip}{\thmskip}{\normalfont}{\parindent}{\bfseries}{.}{0.5em}{\thmname{#1}\thmnumber{\@ifnotempty{#1}{ }\@upn{#2}}\thmnote{ \thmnoteopen #3\thmnoteclose}}\theoremstyle{definition}
\newtheorem{definition}{\definitionname}[chapter]

\newtheorem*{definition*}{\definitionname}
\newtheorem{remark}{\remarkname}[chapter]

\newtheorem*{remark*}{\remarkname}

\newtheorem*{example*}{\examplename}

\newtheorem*{condition*}{\conditionname}

\newtheorem*{task*}{\taskname}

\renewenvironment{proof}[1][\proofname]{\par{\bfseries #1.\kern 5pt}\ignorespaces}{}
\newenvironment{proof*}[1][\proofname]{\par{\bfseries #1\kern 5pt}\ignorespaces}{}

\setcaptionwidth{\linewidth}\renewcommand{\captionfont}{\footnotesize}
\renewcommand\thefigure{\@arabic\c@figure}\renewcommand\thetable{\@arabic\c@table}\renewcommand*\caption@@@normal{\parfillskip0pt plus 2fil\caption@label\captiontext\par}
\newcaptionstyle{nonumber}{\usecaptionmargin\captionfont\onelinecaption{{\parbox[t]{\realcaptionwidth}{\captiontext}}}{\captiontext}}

\def\astsnum#1{\expandafter\@astsnum\csname c@#1\endcsname}\def\@astsnum#1{\ifcase#1\or*\or**\or***\or****\or*****\or******\or*******\or********\or*********\else\@ctrerr\fi}

\let\le\leqslant
\let\leq\leqslant
\let\ge\geqslant
\let\geq\geqslant

\usepackage{accents}
\newcommand{\sbullet}{
\hbox{\fontfamily{cmr}\upshape\mdseries\fontsize{.6\dimexpr(\f@size pt)}{0}\selectfont\textbullet}}

\newcommand{\sast}{
\hbox{\fontfamily{cmr}\upshape\mdseries\fontsize{.5\dimexpr(\f@size pt)}{0}\selectfont\textasteriskcentered}}

\usepackage[hyperref]{xcolor}
\definecolor{darkblue}{cmyk}{0.98,0.74,0,0.42}
\colorlet{linkcolor}{darkblue}
\colorlet{citecolor}{darkblue}

\usepackage[pdfpagelabels=true]{hyperref}
\hypersetup{hidelinks,colorlinks=true,breaklinks=true,linkcolor=linkcolor,citecolor=citecolor,urlcolor=linkcolor,bookmarks=true,bookmarksopen=true,bookmarksnumbered=true}
\renewcommand\@biblabel[1]{#1.}

\let\oldbibliography\thebibliography
\renewcommand{\thebibliography}[1]{\small\oldbibliography{#1}\setlength{\itemsep}{-1.4pt}}

\usepackage{enumitem}
\setlist{nosep}

\usepackage{algorithm}
\usepackage{algpseudocode}
\renewcommand{\ALG@name}{\CYRA\cyrl\cyrg\cyro\cyrr\cyri\cyrt\cyrm}
\algrenewcommand\algorithmicend{{end}}
\algrenewcommand\algorithmicdo{{do}}
\algrenewcommand\algorithmicwhile{{while}}
\algrenewcommand\algorithmicfor{{for}}
\algrenewcommand\algorithmicforall{{for all}}
\algrenewcommand\algorithmicloop{{loop}}
\algrenewcommand\algorithmicrepeat{{repeat}}
\algrenewcommand\algorithmicuntil{{until}}
\algrenewcommand\algorithmicprocedure{{procedure}}
\algrenewcommand\algorithmicfunction{{function}}
\algrenewcommand\algorithmicif{{if}}
\algrenewcommand\algorithmicthen{{then}}
\algrenewcommand\algorithmicelse{{else}}
\algrenewcommand\algorithmicrequire{{Require:}}
\algrenewcommand\algorithmicensure{{Ensure:}}
\algrenewcommand\algorithmicreturn{{return}}

\makeatother

\renewcommand{\keywordsname}{Keywords}

\authorsnoconflict={The authors declare that they have no conflict of interest.}

\begin{document}
	\title{ON THE FINITENESS OF MOMENTS OF THE H\"OLDER NORMS OF SOLUTIONS TO STOCHASTIC DIFFERENTIAL EQUATIONS DRIVEN BY STANDARD AND FRACTIONAL BROWNIAN MOTION WITH HURST INDEX GREATER THAN $1/4$}
	{ON THE FINITENESS OF MOMENTS OF THE H\"OLDER NORMS OF SOLUTIONS TO STOCHASTIC DIFFERENTIAL EQUATIONS DRIVEN BY STANDARD BROWNIAN MOTION AND FRACTIONAL BROWNIAN MOTION WITH HURST INDEX GREATER THAN $1/4$}

    \author{Maksim~Vaskouski}
       {Maksim~Vaskouski}
       {Head of Department, Belarusian State University (Minsk, Belarus)}
       {Head of Department, Belarusian State University (Minsk, Belarus)}
       {Doctor of Physical and Mathematical Sciences}
       {Doctor of Physical and Mathematical Sciences}
       {0000-0001-5769-3678}
       {vaskovskii@bsu.by}

\author{Matsvei~Zorka}
       {Matsvei~Zorka}
       {Student, Belarusian State University (Minsk, Belarus)}
       {Student, Belarusian State University (Minsk, Belarus)}
       {}{}
       {}
       {matwejzorka2005@gmail.com}

\abstract
{We prove that the H\"older norms of solutions to mixed stochastic differential equations driven by standard and fractional Brownian motion with Hurst index greater than $1/4$ have finite moments of all positive orders.}
{We prove that the H\"older norms of solutions to mixed stochastic differential equations driven by standard Brownian motion and fractional Brownian motion with Hurst index greater than $1/4$ have finite moments.}

\keywords
{mixed stochastic differential equation, rough path, Taylor expansion}
{mixed stochastic differential equation, rough path, Taylor expansion}

\selectlanguage{english}
\frenchspacing
\maketitle
\renewcommand{\definitionname}{Definition}
\renewcommand{\propositionname}{Proposition}
\renewcommand{\theoremname}{Theorem}
\renewcommand{\corollaryname}{Corollary}
\renewcommand{\remarkname}{Remark}
	
\section{INTRODUCTION}
	
On a given complete probability space $(\Omega, \mathcal{F}, P)$, consider the multidimensional stochastic differential equation
\begin{equation}\label{eq1}
dY_t=b(Y_t)dt+g(Y_t)dW_t+\sigma(Y_t)dB^H_t, \ t \in [0,T],
\end{equation}
where $b:\mathbb{R}^n \to \mathbb{R}^n,$ $g:\mathbb{R}^n \to \mathbb{R}^{n \times n},$ and $\sigma:\mathbb{R}^n \to \mathbb{R}^{n \times n}$ are deterministic functions. The processes $W_t$ and $B^H_t$ are independent: the former is an $n$-dimensional standard Brownian motion and the latter is an $n$-dimensional fractional Brownian motion with Hurst index $H \in  (\frac{1}{4},1).$

Since the sample paths of $W_t$ and $B^H_t$ are almost surely nowhere differentiable, we interpret (\ref{eq1}) through the corresponding integral equation
\begin{equation}\label{eq1_int}
Y_t=Y_0+\int\limits_0^t b(Y_s)ds+\int\limits_0^t g(Y_s)dW_s+\int\limits_0^t \sigma(Y_s)dB^H_s,
\end{equation}
where the integral with respect to $W_t$ is an It\^o integral and the integral with respect to $B^H_t$ is a pathwise integral. Equation~(\ref{eq1}) is then called a mixed stochastic differential equation.

Mixed stochastic differential equations driven jointly by standard and fractional Brownian motions have attracted considerable interest because they encompass both It\^o stochastic differential equations and classes of stochastic equations driven by fractal noise.
Equation~(\ref{eq1}) thus provides a flexible tool for modeling physical and chemical phenomena as well as financial and economic processes \cite{source1, source2}.

When equation~(\ref{eq1}) is driven by antipersistent fractional Brownian motion, i.e. when $H<\frac{1}{2}$, the paths lack the regularity required by the theory of pathwise Riemann--Stieltjes integration \cite{source3, source4}. Such equations can, however, be studied using rough path theory, developed around the turn of the twenty-first century by T.~Lyons, M.~Gubinelli, M.~Hairer, and others \cite{source5, source6, source7}. A substantial and fairly complete theory is now available for equation~(1) when $H>\frac{1}{3}$ \cite{source8, source9, source10, source11, source12, source13}.

Equation~(\ref{eq1}) with Hurst index $H>\frac{1}{4}$ and $g=0$ was first studied in \cite{source6}, where existence and uniqueness of strong solutions were proved under the assumption that the coefficients and all their partial derivatives are bounded. An existence and uniqueness theorem for equation~(\ref{eq1}) was proved in \cite{source14} under the assumption that $b$ and $\sigma$, together with their partial derivatives through order four, are bounded and that $g$ and its partial derivatives through order five are bounded.

Our aim is to prove that the H\"older norms of strong solutions to equation~(\ref{eq1}) have finite moments. Such results play an important role in the study of both the general and the asymptotic properties of solutions.

Even when $H>\frac{1}{2},$ the standard approach of applying the H\"older, Burkholder, and Gronwall inequalities in succession fails for mixed stochastic differential equations. The main difficulty lies in combining It\^o calculus with pathwise Riemann--Stieltjes integration. For equations~(\ref{eq1}) with $H>\frac{1}{2}$, finiteness of the moments of the H\"older norms of solutions was established in \cite{source15} by passing to the corresponding Stratonovich equation driven by a rough path. The short-time estimates for solutions obtained in \cite{source16} played a central role in that proof. Here we adapt the method of a priori estimates described in \cite[Chapter~8]{source17} for differential equations driven by rough paths with H\"older exponents greater than $\frac{1}{3}.$ The original method relies on inequalities relating the H\"older norms of solutions to those of the remainders in their Taylor expansions on intervals of suitably chosen length. When $H \le \frac{1}{3}$, additional terms in the Taylor expansions are needed, which considerably complicates the argument in \cite{source17}. In particular, terms quadratic in the Taylor remainders prevent one from obtaining the required bounds on the local H\"older norms of solutions in terms of the rough path norms. To overcome this difficulty, we use the sharper remainder estimates obtained in \cite{source18}. In contrast to \cite{source17}, we derive our a priori estimates in the $p$-variation metric rather than in H\"older norms.

\section{PRELIMINARIES ON ROUGH PATHS}

Let $d=1+2n$ and define the $d$-dimensional stochastic process $X_t=(t, W_t, B^H_t).$ Write $H_i$ for the Hurst indices of its components $X_t^{(i)},$ so that $H_1=1,$ $H_2=\ldots= H_{n+1}=\frac{1}{2},$ and $H_{n+2}=\ldots=H_{d}=H.$

Setting
$
\widetilde{f}=\textrm{col}(b, g, \sigma),
$
we consider the equation
\begin{equation}\label{eq2}
dY_t=\widetilde{f}(Y_t)dX_t, \ t\in [0,T].
\end{equation}

Fix $T>0$ and $\alpha \in (\frac{1}{4},\frac{1}{3}].$
Let $V$ and $W$ be finite-dimensional Euclidean spaces. Write $C^\alpha([0,T],V)$ and $C^\alpha_2([0,T],V)$ for the respective spaces of functions $\varphi:[0,T] \to V,$ $\psi:[0,T]^2 \to V$ whose H\"older seminorms
$$
\Vert \varphi \Vert_\alpha:=\sup\limits_{s,t \in [0,T], s \ne t} \frac{|\varphi_t-\varphi_s|}{|t-s|^\alpha}, \
\Vert \psi\Vert_{\alpha,2}:=\sup\limits_{s,t \in [0,T], s \ne t} \frac{|\psi_{s,t}|}{|t-s|^\alpha}.
$$
are finite.

For a two-parameter function $\psi_{s,t}$, we write $\Vert \psi \Vert_{\alpha}$ for $\Vert \psi \Vert_{\alpha,2}.$ For a one-parameter function $\varphi$, we write $\varphi_{s,t}$ for the increment $\varphi_t-\varphi_s.$

For $\varphi \in C^\alpha([0,T],V)$, let $\Vert \varphi\Vert_{C^\alpha}$ denote the H\"older norm
$$
\Vert \varphi\Vert_{C^\alpha}:= \Vert \varphi\Vert_{C([0,T],V)}+\Vert \varphi\Vert_\alpha.
$$

For $p\ge 1,$ let $C^{p-var}([0,T],V)$ and $C_2^{p-var}([0,T],V)$ denote the spaces of continuous functions $\varphi:[0,T] \to V$ and $\psi:[0,T]^2 \to V$, respectively, of finite $p$-variation, i.e.,
$$
\Vert \varphi\Vert_{p-var}=\biggl(\sup\limits_D \sum\limits_{i=1}^n |\varphi_{t_{i-1},t_i}|^p\biggr)^{1/p}<\infty, \ \Vert \psi\Vert_{p-var}=\biggl(\sup\limits_D \sum\limits_{i=1}^n |\psi_{t_{i-1},t_i}|^p\biggr)^{1/p}<\infty,
$$
where the suprema are taken over all finite partitions $D$ with partition points $t_i$ of the interval $[0,T].$

We also define a local seminorm associated with the $p$-variation metric. For $h>0,$ $p\ge 1$, set
$$
\Vert \varphi\Vert_{p-var,h}=\biggl(\sup\limits_D \sum\limits_{i=1}^n |\varphi_{t_{i-1},t_i}|^p\biggr)^{1/p}, \ \Vert \psi\Vert_{p-var,h}=\biggl(\sup\limits_D \sum\limits_{i=1}^n |\psi_{t_{i-1},t_i}|^p\biggr)^{1/p},
$$
where the suprema are taken over all sets $D$ of points $\{t_i\}_{i=0}^n,$ $0\le t_0 <\ldots < t_n \le T,$ satisfying $0<t_n-t_0\le h.$

Let $C_b^k(V,W)$ denote the space of functions $z:V \to W$ for which the norm
$$
\Vert z\Vert_{C_b^k}:=\sum \limits_{i=0}^k \Vert D^i z \Vert_\infty
$$
is finite, where $\Vert D^i z \Vert_\infty=\sup\limits_{X \in V} |D^i z(X)|.$

Let $\mathscr{C}^\alpha([0,T], V)$ denote the space of $\alpha$-H\"older rough paths, i.e., the set of tuples
$\mathbf{X}=(1, \mathbf{X}^1,\mathbf{X}^2, \mathbf{X}^3),$ such that $\mathbf{X}^i \in C^{i\alpha}_2([0,T], V^{\otimes i})$ for each $i=1,2,3,$ and Chen's relation holds for all $s,u,t \in [0,T]$:
$$
\mathbf{X}_{s,t}=\mathbf{X}_{s,u} \boxplus \mathbf{X}_{u,t},
$$
where
$$
(\mathbf{X}_{s,u} \boxplus \mathbf{X}_{u,t})^i=\sum_{j=0}^i \mathbf{X}^j_{s,u} \otimes \mathbf{X}^{i-j}_{u,t}.
$$
The operation $\boxplus$ is multiplication in the truncated tensor algebra $T^{(3)}(V)=\mathop{\bigoplus}\limits_{i=0}^3 V^{\otimes i},$ where $V^{\otimes 0}=\mathbb{R}.$ Thus $\mathbf{X}:[0,T]^2 \to T^{(3)}(V)$ is uniquely determined by the values $\mathbf{X}_{0,t},$ $t \in [0,T],$ since $\mathbf{X}_{s,t}=(\mathbf{X}_{0,s})^{-1} \boxplus \mathbf{X}_{0,t}.$ We shall write $\mathbf{X}_{t}$ for $\mathbf{X}_{0,t}$.

For $\mathbf{X}=(1, \mathbf{X}^1,\mathbf{X}^2, \mathbf{X}^3) \in \mathscr{C}^\alpha([0,T], V)$, set
$$
\Vert\mathbf{X}\Vert_\alpha = \sum\limits_{i=1}^3 \Vert \mathbf{X}^i \Vert_{i\alpha}^{1/i}.
$$

A rough path $\mathbf{X}=(1, \mathbf{X}^1,\mathbf{X}^2, \mathbf{X}^3)$ is called geometric if $$\textrm{Sym}(\mathbf{X}^i_{s,t})=\frac{1}{i!}(\mathbf{X}^1_{s,t})^{\otimes i} \ \forall i=1,2,3.$$
We denote the set of geometric rough paths by $\mathscr{C}_g^\alpha([0,T], V)$.

We call $\mathbf{Z} \in \mathscr{C}^\alpha([0,T], V)$ a rough path over $Z\in C^\alpha([0,T],V)$ if $\mathbf{Z}_{0,t}^1=Z_t$ for every $t \in [0,T].$

If $Z_t$ is Lipschitz, the canonical geometric rough path $\mathbf{Z}=(1,\mathbf{Z}^1, \mathbf{Z}^2, \mathbf{Z}^3)$ over $Z$ is defined by
$$
\mathbf{Z}^i_{s,t}=\int \limits_{s<t_1<\ldots<t_i<t} dZ_{t_1}\otimes \ldots \otimes dZ_{t_i}, \ 0\le s \le t\le T,
$$
where the integrals on the right are Riemann--Stieltjes integrals. For Lipschitz paths $Z_t$, we shall always use their canonical geometric lifts.


Let $p=\frac{1}{\alpha}.$ Write $\Omega_p^\infty(\mathbb{R}^d)$ for the set of rough paths $\mathbf{X} \in \mathscr{C}^\alpha([0,T],\mathbb{R}^d)$ for which $\mathbf{X}^1_{0,t}$ is Lipschitz, equipped with the metric
$$
d_p(\mathbf{X}, \mathbf{Y})=\sup\limits_{1\le k \le [p]} \biggl(\sup\limits_D \sum\limits_l |\mathbf{X}^k_{t_{l-1}, t_l}-\mathbf{Y}^k_{t_{l-1}, t_l}|^{p/k}\biggr)^{k/p}+\sup\limits_{t \in [0,T]} |\mathbf{X}^1_{0,t}-\mathbf{Y}^1_{0,t}|,
$$
where the supremum over $D$ ranges over all finite partitions with partition points $t_l$ of the interval $[0,T].$

For $p=\frac{1}{\alpha}$ and $\mathbf{X}=(1, \mathbf{X}^1,\mathbf{X}^2, \mathbf{X}^3) \in \mathscr{C}^\alpha([0,T], V)$, set
$$
\Vert \mathbf{X}\Vert_{p-var} = \biggl( \sum\limits_{i=1}^3 \Vert \mathbf{X}^i_{p/i-var} \Vert^{p/i}\biggr)^{1/p}.
$$

Let $X\in C^\alpha([0,T],V)$, and let $\mathbf{X}=(1, \mathbf{X}^1,\mathbf{X}^2, \mathbf{X}^3)$ be a rough path over $X.$
A path $Y_t \in C^\alpha([0,T], W)$ is said to be weakly controlled by the rough path $\mathbf{X} \in \mathscr{C}^\alpha([0,T],V),$ if there exist functions $Y^{(1)}:[0,T] \to \mathcal{L}(V,W),$ $Y^{(2)}:[0,T] \to \mathcal{L}(V^{\otimes 2},W),$ called Gubinelli derivatives, such that
$$
Y_{s,t}=Y_s^{(1)}\mathbf{X}^1_{s,t}+Y_s^{(2)}\mathbf{X}^{2}_{s,t}+R^{Y,3}_{s,t},$$
$$
Y^{(1)}_{s,t}=Y^{(2)}_s\mathbf{X}^1_{s,t}+R^{Y,2}_{s,t},
$$
$$
Y^{(2)}_{s,t}=R^{Y,1}_{s,t};
$$
and each remainder $R^{Y,i}$ has finite H\"older seminorm $\Vert R^{Y,i}\Vert_{i\alpha},$ $i=1,2, 3.$ We also write $Y'$ and $Y''$ for the Gubinelli derivatives.

Define the Banach space
$$\mathcal{D}^\alpha_\mathbf{X}([0,T],W)=\biggl\{(Y, Y^{(1)}, Y^{(2)}): Y \in C^\alpha([0,T], W), \sum\limits_{i=1}^3 \Vert R^{Y,i} \Vert_{i\alpha}<\infty\biggr\}$$
with seminorm and norm given, respectively, by
$$
\Vert \mathbf{Y}\Vert_{\mathbf{X},\alpha}=\sum\limits_{i=1}^3 \Vert R^{Y,i} \Vert_{i\alpha},
$$
$$\Vert \mathbf{Y} \Vert_{\mathcal{D}^\alpha_\mathbf{X}}=\sum_{i=0}^{2} |Y_0^{(i)}| + \Vert \mathbf{Y}\Vert_{\mathbf{X},\alpha},$$ where $\mathbf{Y}=(Y, Y^{(1)}, Y^{(2)}) \in \mathcal{D}^\alpha_\mathbf{X}([0,T],W)$ and $Y_t^{(0)}=Y_t.$

Let $\mathbf{X}=(1, \mathbf{X}^1,\mathbf{X}^2, \mathbf{X}^3)\in \mathscr{C}^\alpha([0,T],V),$ $(Y, Y^{(1)},Y^{(2)})\in \mathcal{D}^\alpha_\mathbf{X}([0,T], W).$ Fix $s,t \in [0,T],$ $s < t,$ and let $\mathcal{P}$ be any finite partition of $[s,t]$.

We define the pathwise integral $\int\limits_s^t Y_r d\mathbf{X}_r$ as the following limit of compensated Riemann sums, provided the limit exists, is finite, and is independent of the choice of partitions of $[s,t]$:
$$
\int\limits_s^t Y_r d\mathbf{X}_r:=\lim\limits_{|\mathcal{P}| \to 0} \sum\limits_{[u,v] \in \mathcal{P}} \sum \limits_{i=0}^{2} Y_u^{(i)}\mathbf{X}^{i+1}_{u,v}.
$$

\begin{proposition}\cite{source18}\label{prop1} Let $V$ and $W$ be finite-dimensional Euclidean spaces. Suppose that $\alpha \in (\frac{1}{4},\frac{1}{3}]$, $p=\frac{1}{\alpha},$ $\mathbf{X}=(1,\mathbf{X}^1, \mathbf{X}^2, \mathbf{X}^3)\in \mathscr{C}^\alpha([0,T],V),$ $(Y,Y^{(1)}, Y^{(2)})\in \mathcal{D}^\alpha_\mathbf{X}([0,T], W).$ Then, for all $s,$ $t \in [0,T]$, the integral $\int_s^t Y_r d\mathbf{X}_r$ is well defined, and there exists a constant $C=C(\alpha)$ such that $$\biggl|\int\limits_s^t Y_r d\mathbf{X}_r-\sum\limits_{i=0}^2 Y_s^{(i)}\mathbf{X}_{s,t}^{i+1} \biggr| \le C\sum\limits_{i=1}^3 \Vert \mathbf{X}^{4-i}\Vert_{p/(4-i)-var} \Vert R^{Y,i}\Vert_{p/i-var},$$ where all seminorms on the right are taken over $[s,t].$
\end{proposition}

\section{CONSTRUCTION OF A ROUGH PATH OVER $X_t=(t, W_t, B^H_t)$}

Define the piecewise linear approximations of $X_t$ by
$$
X_{m,t}=X_{t_{l-1}^m}+(t-t_{l-1}^m)X_{t_{l-1}^m, t_l^m}; t \in [t_{l-1}^m, t_l^m); l=1,\ldots, 2^m; t_l^m=Tl/2^m.
$$

For each $i=1,2,3$, define the level-$i$ iterated integral of $X_{m,t}$ by
$$
\mathbf{X}^i_{m; s,t}=\int \limits_{s<t_1<\ldots<t_i<t} dX_{m,t_1}\otimes \ldots \otimes dX_{m,t_i},  \ 0\le s \le t\le T,
$$
and set $\mathbf{X}_{m;s,t}=(1,\mathbf{X}^1_{m; s,t}, \mathbf{X}^2_{m; s,t}, \mathbf{X}^3_{m; s,t}).$

There exist constants $C>0,$ $\rho>\frac{1}{4}$ such that, for all $s,t \in [0,T],$ $\tau>0$,
$$
\mathbb{E}(|X_t-X_s|^2) \le C|t-s|^{2\rho},
$$
$$
\mathbb{E}((X_t-X_s)(X_{t+\tau}-X_{s+\tau}))\le C\tau^{2\rho}\biggl|\frac{t-s}{\tau}\biggr|^2, \ |t-s|\le \tau,
$$
Hence, by Theorem~2 of \cite{source6}, for every $p>\frac{1}{H}$ we have, almost surely,
$$
\lim\limits_{m \to \infty} d_p(\mathbf{X}_m, \mathbf{X})=0
$$
for some process $\mathbf{X}_{s,t}=(1, \mathbf{X}^1_{s,t}, \mathbf{X}^2_{s,t}, \mathbf{X}^3_{s,t})$ taking values in $T^{(3)}(\mathbb{R}^d);$
moreover, $\mathbf{X}^1_{0,t}=X_t.$

By Theorem~2 of \cite{source6}, the process $\mathbf{X}$ satisfies Chen's relation
$$
\mathbf{X}_{s,u} \boxplus \mathbf{X}_{u,t}=\mathbf{X}_{s,t}, \forall s\le u \le t.
$$

Fix $\alpha \in (\frac{1}{4},H)$.
For every $p>\frac{1}{H}$, the approximating rough paths $\mathbf{X}_m=(1, \mathbf{X}^1_{m}, \mathbf{X}^2_{m}, \mathbf{X}^3_{m})$ converge almost surely in the $p$-variation metric to $\mathbf{X},$ and $\mathbf{X}_m \in \mathscr{C}_g^\alpha([0,T],\mathbb{R}^d)$ almost surely. It follows that $\mathbf{X} \in \mathscr{C}_g^\alpha([0,T],\mathbb{R}^d)$ almost surely.

Define the process $\widetilde{\mathbf{X}}_{s,t}=(1,\widetilde{\mathbf{X}}^1_{s,t}, \widetilde{\mathbf{X}}^2_{s,t}, \widetilde{\mathbf{X}}^3_{s,t})$ by
$$\widetilde{\mathbf{X}}^1_{s,t}=\mathbf{X}^1_{s,t},$$ $$\widetilde{\mathbf{X}}^2_{s,t}=\mathbf{X}^2_{s,t}+A_{s,t},$$
$$\widetilde{\mathbf{X}}^3_{s,t}=\mathbf{X}^3_{s,t}+\int\limits_s^t A_{s,r} \otimes dX_r+\int\limits_s^t X_{s,r}\otimes dA_r,$$ 
where $A_{t}$ is the diagonal $(d\times d)$ matrix with nonzero entries $A_{t}^{(i,i)}=-\frac{1}{2}t,$ $i=2,\ldots, n+1.$

\begin{proposition}\cite{source14} \label{prop3}
Almost surely, $\widetilde{\mathbf{X}} \in \mathscr{C}^\alpha([0,T],\mathbb{R}^d)$.
\end{proposition}

Alongside equation~(\ref{eq2}), consider the following It\^o and Stratonovich rough differential equations, respectively:
\begin{equation}\label{eq6}
dY_t=\widetilde{f}(Y_t)d\widetilde{\mathbf{X}}_t, \ t \in [0,T].
\end{equation}

\begin{equation}\label{eq7}
dY_t=f(Y_t)d \mathbf{X}_t, \ t \in [0,T],
\end{equation}
where $$f=\textrm{col}(\widetilde{b}, g,\sigma), \ \widetilde{b}_j=b_j-\frac{1}{2}\sum\limits_{i,k=1}^n\frac{\partial g_{ji}}{\partial X_k}g_{ki}, \ j=1,\ldots,n.$$

\begin{definition} A solution to equation~(\ref{eq7}) is a $\mathcal{D}^\alpha_\mathbf{X}([0,T],\mathbb{R}^n)$-valued random variable $\mathbf{Y}=(Y, Y', Y'')$ on the probability space $(\Omega,\mathcal{F},P),$ such that the following conditions hold almost surely:
1) the processes $Y_t$ and $f(Y_t)$ are weakly controlled by the rough path $\mathbf{X}$;
2) for every $t \in [0,T]$, $$Y_t = Y_0 + \int\limits_0^t f(Y_s) d\mathbf{X}_s,$$
where the integral on the right is a pathwise integral, and $Y'_t=f(Y_t),$ $Y''_t=(f(Y_t))'=Df(Y_t)Y'_t,$ $(f(Y_t))''=Df(Y_t)Y''_t+D^2f(Y_t)(Y_t')^{\otimes 2}.$ Let $\xi:\Omega \to \mathbb{R}^n$ be an $\mathcal{F}_0$-measurable random variable.
A solution $\mathbf{Y}=(Y, Y', Y'')$ to equation~(\ref{eq7}) with initial condition $Y_0=\xi$ is called \textbf{unique} if, for every solution $\mathbf{Z}=(Z, Z', Z'')$ to equation~(\ref{eq7}) with initial condition $Y_0=\xi$, we have $P(Y_t=Z_t \  \forall t \in [0,T])=1.$
A solution $\mathbf{Y}=(Y, Y', Y'')$ to equation~(\ref{eq7}) with initial condition $Y_0=\xi$ is called \textbf{strong} if the process $Y_t$ is adapted to the filtration of $\sigma$-algebras generated by the random variable $\xi$ and the process $X_t.$
\end{definition}

\begin{definition} A strong solution to equation~(\ref{eq1}) is a stochastic process $\mathbf{Y}_t=(Y_t, Y'_t, Y''_t) \in \mathcal{D}^\alpha_\mathbf{X}([0,T],\mathbb{R}^n),$ defined on the probability space $(\Omega,\mathcal{F},P)$ and adapted to the filtration of $\sigma$-algebras generated by the initial condition $Y_0$ and the process $X_t,$ such that the following conditions hold almost surely:
1) the processes $Y_t$ and $\widetilde{f}(Y_t)$ are weakly controlled by the rough path $\widetilde{\mathbf{X}}$;
2) for every $t \in [0,T]$, $$Y_t = Y_0 + \int\limits_0^t \widetilde{f}(Y_s) d\widetilde{\mathbf{X}}_s.$$
\end{definition}

\begin{proposition}\cite{source14} \label{prop4}
Suppose that $b \in C^4_b(\mathbb{R}^n, \mathbb{R}^n),$ $g \in C^5_b(\mathbb{R}^n, \mathbb{R}^{n\times n}),$ and $\sigma \in C^4_b(\mathbb{R}^n, \mathbb{R}^{n\times n}).$ Then, for every random variable $\xi:\Omega \to \mathbb{R}^n$, equation~(\ref{eq1}) with initial condition $Y_0=\xi$ has a unique strong solution.
\end{proposition}

\begin{proposition}\cite{source14} \label{prop5}
Let $Y_t$ be a strong solution to equation~(\ref{eq7}) with initial condition $Y_0=\xi$. Then $$
\int\limits_0^t f(Y_s)d\mathbf{X}_s=\int\limits_0^t \widetilde{f}(Y_s)d\widetilde{\mathbf{X}}_s,$$
so a strong solution to equation~(\ref{eq7}) is a strong solution to equation~(\ref{eq6}), where $(f(Y_s))':=(\widetilde f(Y_s))',$ $(f(Y_s))'':=(\widetilde f(Y_s))''.$
\end{proposition}

\begin{proposition}\cite{source18}\label{prop2}
Let $V, W, U$ be finite-dimensional Euclidean spaces, let $\alpha \in (1/4, 1/3]$ and $p = 1/\alpha$, and suppose that
$X = (1, \mathbf{X}^1, \mathbf{X}^2, \mathbf{X}^3) \in \mathscr{C}^\alpha_g([0, T], V)$ and that $Y = (Y, Y', Y'') \in \mathcal{D}^\alpha_X([0, T], W)$ is a strong solution to equation~(\ref{eq7}) with initial condition $Y_0=\xi$ for $f \in C_b^3(W, L(V, W))$ and set $Z = f(Y)$, $Z' = Df(Y)Y'$, and $Z'' = Df(Y)Y'' + D^2f(Y)Y'^{\otimes 2}$.
Then $(Z, Z', Z'') \in \mathcal{D}^\alpha_X([0, T], U)$ and, for all $s, t \in [0, T]$ with $s < t$,
the following estimates hold:
\begin{equation} \label{eq:RZ3_new}
\begin{aligned}
\|R^{Z,3}\|_{p/3\text{-var}, [s,t]^2} \leqslant C_f \cdot \Big(
&\|Y\|_{p\text{-var}, [s,t]} \|\mathbf{X}^2\|_{p/2\text{-var}, [s,t]^2} 
+ \|Y\|_{p\text{-var}, [s,t]}^2 \|\mathbf{X}^1\|_{p\text{-var}, [s,t]} \\
&+ \|R^{Y,3}\|_{p/3\text{-var}, [s,t]^2} (1 + \|\mathbf{X}^1\|_{p\text{-var}, [s,t]}) \\
&+ \|\mathbf{X}^2\|_{p/2\text{-var}, [s,t]^2} \|\mathbf{X}^1\|_{p\text{-var}, [s,t]} \Big),
\end{aligned}
\end{equation}
\begin{equation}\label{eq:RZ2}
\begin{aligned}
\|R^{Z,2}\|_{p/2\text{-var}, [s,t]^2} \leqslant  C_f \left(\|\mathbf{X}^2\|_{p/2\text{-var}, [s,t]^2} + \|R^{Y, 3}\|_{p/3\text{-var}, [s,t]^2} + \|Y\|_{p\text{-var}, [s,t]}^2\right),
\end{aligned}
\end{equation}
\begin{equation} \label{eq:RZ1}
\|R^{Z,1}\|_{p\text{-var}, [s,t]} \leqslant C_f \|Y\|_{p\text{-var}, [s,t]},
\end{equation}
where the constant $C_f$ is independent of $X, Y$ and all seminorms are taken over $[s, t]$.
\end{proposition}

The proof proceeds in three steps.

\textbf{Step 1. Estimate for $R^{f(Y), 3}_{s,t}$.}
By Taylor's formula, the remainder $R^{f(Y), 3}_{s,t} \equiv Z_{s,t} - Z'_s \mathbf{X}^1_{s,t} - Z''_s \mathbf{X}^2_{s,t}$ admits the following representation, in which square brackets and the tensor product symbol have the same meaning:
\begin{equation} \label{eq:integral_R3}
\begin{aligned}
R^{f(Y), 3}_{s,t} = &\int_0^1 \int_0^1 D^2f(Y_s + \eta\xi Y_{s,t}) [\eta Y_{s,t}, Y''_s \mathbf{X}^2_{s,t}] \,d\xi\,d\eta + \int_0^1 Df(Y_s + \eta Y_{s,t}) R^{Y, 3}_{s,t} \,d\eta \\
&+ \int_0^1 \int_0^1 [D^2f(Y_s + \xi\eta Y_{s,t}) - D^2f(Y_s)] [\eta Y_{s,t}, Y'_s \mathbf{X}^1_{s,t}] \,d\xi\,d\eta \\
&+ \frac{1}{2} D^2f(Y_s) [Y''_s \mathbf{X}^2_{s,t}, Y'_s \mathbf{X}^1_{s,t}] + \frac{1}{2} D^2f(Y_s) [R^{Y, 3}_{s,t}, Y'_s \mathbf{X}^1_{s,t}].
\end{aligned}
\end{equation}
We estimate the norms of the terms in (\ref{eq:integral_R3}).

\textbf{First term.} Set
\[
I_1 := \int_0^1\!\!\int_0^1 D^2f\bigl(Y_s+\eta\xi Y_{s,t}\bigr) [\eta Y_{s,t}, Y''_s \mathbf{X}^2_{s,t}] \,d\xi\,d\eta .
\]
The integral exists because the integrand is continuous. The assumptions on $f$ give $\|D^2f(z)\|\le \|f\|_{C^2_b}\le C_f$. Hence the norm of the integrand satisfies
\[
\bigl\|D^2f\bigl(Y_s+\eta\xi Y_{s,t}\bigr) [\eta Y_{s,t}, Y''_s \mathbf{X}^2_{s,t}]\bigr\| \le C_f \eta \|Y_{s,t}\| \|Y''_s \mathbf{X}^2_{s,t}\|.
\]
Since $Y''_s \in L(V^{\otimes 2}, W)$ and the operator norm is compatible with the norm on $V^{\otimes 2}$, we have $\|Y''_s \mathbf{X}^2_{s,t}\| \le \|Y''_s\| \|\mathbf{X}^2_{s,t}\|$. Moreover, $Y''_s = Df(Y_s)f(Y_s)$ gives $\|Y''_s\|\le \|f\|_{C^1_b}^2 \le C_f^2$, so
\[
\bigl\|D^2f\bigl(Y_s+\eta\xi Y_{s,t}\bigr) [\eta Y_{s,t}, Y''_s \mathbf{X}^2_{s,t}]\bigr\| \le C_f^3 \eta \|Y_{s,t}\| \|\mathbf{X}^2_{s,t}\|.
\]
By definition, $\|Y_{s,t}\| \|\mathbf{X}^2_{s,t}\| = \|Y_{s,t} \otimes \mathbf{X}^2_{s,t}\|$. Integrating the preceding inequality over $\xi\in[0,1]$ and $\eta\in[0,1]$ yields
\[
\|I_1\| \le C_f^3 \|Y_{s,t} \otimes \mathbf{X}^2_{s,t}\| \int_0^1\!\!\int_0^1 \eta\,d\xi\,d\eta = \frac{1}{2} C_f^3 \|Y_{s,t} \otimes \mathbf{X}^2_{s,t}\|.
\]

\textbf{Second term.} Set
$
I_2 = \int_0^1 Df\bigl(Y_s+\eta Y_{s,t}\bigr) R^{Y,3}_{s,t} \,d\eta 
$. 
By definition, $\|Df(z)\|\le C_f$, so
\[
\|I_2\| \le \int_0^1 C_f \|R^{Y,3}_{s,t}\| \,d\eta = C_f \|R^{Y,3}_{s,t}\|.
\]

\textbf{Third term.} Set
\[
I_3 = \int_0^1\!\!\int_0^1 [D^2f(Y_s + \xi\eta Y_{s,t}) - D^2f(Y_s)] [\eta Y_{s,t}, Y'_s \mathbf{X}^1_{s,t}] \,d\xi\,d\eta .
\]
Since $D^2f$ is Lipschitz with constant $C_f$, the norm of the difference of the operators is at most $C_f \|Y_{s,t}\|$. Hence
\[
\bigl\|[D^2f(Y_s + \xi\eta Y_{s,t}) - D^2f(Y_s)] [\eta Y_{s,t}, Y'_s \mathbf{X}^1_{s,t}]\bigr\| \le C_f \|Y_{s,t}\| \eta \|Y_{s,t}\| \|Y'_s \mathbf{X}^1_{s,t}\|.
\]
Using $\|Y'_s\| \le C_f$ and $\|Y'_s \mathbf{X}^1_{s,t}\| \le C_f \|\mathbf{X}^1_{s,t}\|$, we obtain
\[
C_f \|Y_{s,t}\| \eta \|Y_{s,t}\| \|Y'_s \mathbf{X}^1_{s,t}\| \le C_f^2 \eta \|Y_{s,t}\|^2 \|\mathbf{X}^1_{s,t}\| = \eta C_f^2  \|Y_{s,t} \otimes Y_{s,t} \otimes \mathbf{X}^1_{s,t}\|.
\]
Integration now gives
\[
\|I_3\| \le \frac{1}{2} C_f^2 \|Y_{s,t} \otimes Y_{s,t} \otimes \mathbf{X}^1_{s,t}\|.
\]

\textbf{Fourth term.} This term is
\[
I_4 = \frac{1}{2} D^2f(Y_s) [Y''_s \mathbf{X}^2_{s,t}, Y'_s \mathbf{X}^1_{s,t}].
\]
Since the norms of $Y''_s$ and $Y'_s$ are bounded by $C_f$, we have
\[
\|I_4\| \le \frac{1}{2} C_f \|Y''_s \mathbf{X}^2_{s,t}\| \|Y'_s \mathbf{X}^1_{s,t}\| \le \frac{1}{2} C_f^3 \|\mathbf{X}^2_{s,t} \otimes \mathbf{X}^1_{s,t}\|.
\]

\textbf{Fifth term.} This term is
\[
I_5 = \frac{1}{2} D^2f(Y_s) [R^{Y,3}_{s,t}, Y'_s \mathbf{X}^1_{s,t}].
\]
As above, the definition of $f$ and the tensor product norm give
\[
\|I_5\| \le \frac{1}{2} C_f \|R^{Y,3}_{s,t}\| \|Y'_s \mathbf{X}^1_{s,t}\| \le \frac{1}{2} C_f^2 \|R^{Y,3}_{s,t} \otimes \mathbf{X}^1_{s,t}\|.
\]

Summing the estimates for $I_1,\ldots,I_5$ and relabeling the constant $C_f$ gives
\begin{equation} \label{eq:pointwise_R3_tensor}
\| R^{f(Y), 3}_{s,t} \| \le C_f \Big( 
\| Y_{s,t} \otimes \mathbf{X}^2_{s,t} \| 
+ \| R^{Y, 3}_{s,t} \| 
+ \| Y_{s,t} \otimes Y_{s,t} \otimes \mathbf{X}^1_{s,t} \| 
+ \| \mathbf{X}^2_{s,t} \otimes \mathbf{X}^1_{s,t} \| 
+ \| R^{Y, 3}_{s,t} \otimes \mathbf{X}^1_{s,t} \| \Big).
\end{equation}

\medskip

\textbf{Step 2. Estimate for the $p/3$-variation of $R^{Z, 3}_{s, t}$.} Recall that the $p/3$-variation of a two-parameter map
on $[s,t]$ is defined by taking the supremum over all finite
partitions
$\Pi=\{s=t_0<t_1<\cdots<t_n=t\}$:
\[
\|A\|_{p/3\text{-var};[s,t]}
=\left( \sup\limits_{\Pi}
\sum_{i=0}^{n-1}
\|A_{t_i,t_{i+1}}\|^{p/3}
\right)^{3/p}.
\]

If, for all $s\leq u\leq v\leq t$,
we have $\|A_{u,v}\|\leq \sum_{j=1}^m \|B^j_{u,v}\|$, then Minkowski's inequality gives
\[
\|A\|_{p/3\text{-var};[s,t]}
\leq
\sum_{j=1}^m
\|B^j\|_{p/3\text{-var};[s,t]}.
\]

We apply this estimate and H\"older's inequality to (\ref{eq:pointwise_R3_tensor}). For the first term, the identity
$
\frac{3}{p}=\frac{1}{p}+\frac{1}{p/2},
$
gives
\[
\big\|Y_{u,v}\otimes \mathbf{X}^2_{u,v}\big\|_{p/3\text{-var};[s,t]}
\leq
\|Y\|_{p\text{-var};[s,t]}
\|\mathbf{X}^2\|_{p/2\text{-var};[s,t]}.
\]
The second term is estimated directly:
\[
\big\|R^{Y,3}\big\|_{p/3\text{-var};[s,t]}
=
\|R^{Y,3}\|_{p/3\text{-var};[s,t]}.
\]
For the third term, we first apply H\"older's inequality with $\frac{1}{p/2} = \frac{1}{p} + \frac{1}{p}$,
\[
\big\|(u,v)\mapsto
Y_{u,v}\otimes Y_{u,v}\big\|_{p/2\text{-var};[s,t]}
\leq
\|Y\|_{p\text{-var};[s,t]}^2
\]
and then use the preceding bound and apply H\"older's inequality again with $\frac{1}{p/3} = \frac{1}{p} + \frac{1}{p/2}$:
\[
\big\|Y_{u,v}\otimes Y_{u,v}\otimes \mathbf{X}^1_{u,v}
\big\|_{p/3\text{-var};[s,t]}
\leq
\|Y\|_{p\text{-var};[s,t]}^2
\|\mathbf{X}^1\|_{p\text{-var};[s,t]}.
\]

Similarly,
\[
\big\|\mathbf{X}^2_{u,v}\otimes \mathbf{X}^1_{u,v}
\big\|_{p/3\text{-var};[s,t]}
\leq
\|\mathbf{X}^2\|_{p/2\text{-var};[s,t]}
\|\mathbf{X}^1\|_{p\text{-var};[s,t]}.
\]

It remains to estimate the last term in (\ref{eq:pointwise_R3_tensor}). For all
$s\leq u\leq v\leq t$, the definition of $p$-variation gives
\[
\|\mathbf{X}^1_{u,v}\|
\leq
\|\mathbf{X}^1\|_{p\text{-var};[s,t]},
\]
Hence for every partition
$\Pi=\{s=t_0<\cdots<t_n=t\}$ we have
\[
\begin{aligned}
&\sum_{i=0}^{n-1}
\big\|R^{Y,3}_{t_i,t_{i+1}}
       \otimes \mathbf{X}^1_{t_i,t_{i+1}}\big\|^{p/3}
\leq
\|\mathbf{X}^1\|_{p\text{-var};[s,t]}^{p/3}
\sum_{i=0}^{n-1}
\|R^{Y,3}_{t_i,t_{i+1}}\|^{p/3}.
\end{aligned}
\]
Taking the supremum over all partitions and then raising to the power $3/p$ gives
\[
\big\|R^{Y,3}_{u,v}\otimes \mathbf{X}^1_{u,v}
\big\|_{p/3\text{-var};[s,t]}
\leq
\|R^{Y,3}\|_{p/3\text{-var};[s,t]}
\|\mathbf{X}^1\|_{p\text{-var};[s,t]}.
\]

Combining these five estimates by Minkowski's inequality
and using the pointwise bound (\ref{eq:pointwise_R3_tensor}), we obtain the desired estimate:
\[
\begin{aligned}
\|R^{Z,3}\|_{p/3\text{-var};[s,t]}
\leq C_f\Big(&
\|Y\|_{p\text{-var};[s,t]}
\|\mathbf{X}^2\|_{p/2\text{-var};[s,t]}
+
\|Y\|_{p\text{-var};[s,t]}^2
\|\mathbf{X}^1\|_{p\text{-var};[s,t]}
\\
&+
\|R^{Y,3}\|_{p/3\text{-var};[s,t]}
\big(1+\|\mathbf{X}^1\|_{p\text{-var};[s,t]}\big)
+
\|\mathbf{X}^2\|_{p/2\text{-var};[s,t]}
\|\mathbf{X}^1\|_{p\text{-var};[s,t]}
\Big).
\end{aligned}
\]

\textbf{Step 3. Estimates for $R^{f(Y), 2}$ and $R^{f(Y), 1}$.}

\textbf{Estimate for $R^{f(Y), 1}_{s,t}$.}
By definition, $R^{f(Y), 1}_{s,t} = Z''_{s,t}$, where $Z''_s = Df(Y_s) Y''_s + D^2f(Y_s) (Y'_s)^{\otimes 2}$. Moreover, the definition of a solution gives $Y'_s = f(Y_s)$ and $Y''_s = Df(Y_s) f(Y_s)$, so that $Z''_s = G(Y_s)$, where $G(y) = Df(y) Df(y) f(y) + D^2f(y) (f(y))^{\otimes 2}$. Since $f \in C^3_b$, we have $G \in C^1_b(W, L(V^{\otimes 2}, W))$ and $\|DG\|_\infty \le C_f$. Thus \[Z''_{s,t} = G(Y_t) - G(Y_s) = \int_0^1 DG(Y_s + \eta Y_{s,t}) Y_{s,t} \,d\eta.\]

The integrand is continuous, so the Riemann integral exists. Since $\|DG(z)\| \le C_f$ for every $z \in W$, we have
\[
\|Z''_{s,t}\| \le \int_0^1 \|DG(Y_s + \eta Y_{s,t})\| \|Y_{s,t}\| \,d\eta \le C_f \|Y_{s,t}\|.
\]
It follows that $\|R^{f(Y), 1}_{s,t}\| \le C_f \|Y_{s,t}\|$. Taking the $p$-variation gives
\[
\|R^{f(Y), 1}\|_{p\text{-var}, [s,t]} \le C_f \|Y\|_{p\text{-var}, [s,t]}.
\]

\textbf{Estimate for $R^{f(Y), 2}_{s,t}$.}
By definition, $R^{f(Y), 2}_{s,t} = Z'_{s,t} - Z''_s \mathbf{X}^1_{s,t}$, where $Z'_s = Df(Y_s) Y'_s = Df(Y_s) f(Y_s)$. Set $H(y) = Df(y) f(y)$. Then $Z'_s = H(Y_s)$ and $Z'_{s,t} = H(Y_t) - H(Y_s)$. Since $H \in C^2_b(W, L(V, W))$, Taylor's formula gives
\begin{equation*}
    H(Y_t) - H(Y_s) = \int_0^1 DH(Y_s + \eta Y_{s,t}) Y_{s,t} \,d\eta = DH(Y_s) Y_{s,t} + \int_0^1 \int_0^1 D^2H(Y_s + \xi\eta Y_{s,t}) (\eta Y_{s,t})^{\otimes 2} \,d\xi \,d\eta.
\end{equation*}

Substituting the expansion $Y_{s,t} = f(Y_s) \mathbf{X}^1_{s,t} + Y''_s \mathbf{X}^2_{s,t} + R^{Y, 3}_{s,t}$ gives
\[
DH(Y_s) Y_{s,t} = DH(Y_s) \bigg(f(Y_s) \mathbf{X}^1_{s,t} + Y''_s \mathbf{X}^2_{s,t} + R^{Y, 3}_{s,t}\bigg).
\]

Since $DH(Y_s) f(Y_s) = D^2f(Y_s) (f(Y_s))^{\otimes 2} + Df(Y_s) Df(Y_s) f(Y_s) = Z''_s$, we have $DH(Y_s) f(Y_s) \mathbf{X}^1_{s,t} = Z''_s \mathbf{X}^1_{s,t}$ and hence
\begin{equation}\label{eq:rfy_expression}
    R^{f(Y), 2}_{s,t} = Z'_{s,t} - Z''_s \mathbf{X}^1_{s,t} = DH(Y_s) [Y''_s \mathbf{X}^2_{s,t} + R^{Y, 3}_{s,t}] + \int_0^1 \int_0^1 D^2H(Y_s + \xi\eta Y_{s,t}) (\eta Y_{s,t})^{\otimes 2} \,d\xi \,d\eta.
\end{equation}

We estimate the norms of the terms in (\ref{eq:rfy_expression}). Since $\|DH\|_\infty \le C_f$ and $\|D^2H\|_\infty \le C_f$, we have
\[
\|DH(Y_s) \bigg(Y''_s \mathbf{X}^2_{s,t} + R^{Y, 3}_{s,t}\bigg)\| \le C_f (\|Y''_s \mathbf{X}^2_{s,t}\| + \|R^{Y, 3}_{s,t}\|) \le C_f^3 (\|\mathbf{X}^2_{s,t}\| + \|R^{Y, 3}_{s,t}\|),
\]
where we have used $\|Y''_s\| \le C_f^2$ and assumed, without loss of generality, that $C_f \ge 1$. For the quadratic remainder, we have
\[
\left\|\int_0^1 \int_0^1 D^2H(Y_s + \xi\eta Y_{s,t}) (\eta Y_{s,t})^{\otimes 2} \,d\xi \,d\eta\right\| \le C_f \|Y_{s,t}\|^2 \int_0^1 \int_0^1 \eta^2 \,d\xi \,d\eta = \frac{1}{3} C_f \|Y_{s,t}\|^2 \le C_f \|Y_{s,t} \otimes Y_{s,t}\|.
\]

Thus
\[
\|R^{f(Y), 2}_{s,t}\| \le C_f \left(\|\mathbf{X}^2_{s,t}\| + \|R^{Y, 3}_{s,t}\| + \|Y_{s,t} \otimes Y_{s,t}\|\right).
\]

We now take the $p/2$-variation, applying the properties of $p$-variation to each term in the pointwise estimate. First, by definition, $\|\mathbf{X}^2_{s,t}\|_{p/2\text{-var}, [s,t]^2} = \|\mathbf{X}^2\|_{p/2\text{-var}, [s,t]^2}$. Second, monotonicity of $p$-variation in the exponent gives $\|R^{Y, 3}_{s,t}\|_{p/2\text{-var}, [s,t]^2} \le \|R^{Y, 3}\|_{p/3\text{-var}, [s,t]^2}$, since $p/2 > p/3$. Finally, $\|Y_{s,t} \otimes Y_{s,t}\|_{p/2\text{-var}, [s,t]^2} \le \|Y \otimes Y\|_{p/2\text{-var}, [s,t]^2} \le \|Y\|_{p\text{-var}, [s,t]}^2$,
where the last inequality follows from H\"older's inequality for $p$-variation with exponents $r = p/2$, $p_1 = p$, and $p_2 = p$, since $\frac{1}{p/2} = \frac{1}{p} + \frac{1}{p}$.

Summing these bounds and using the subadditivity of $p/2$-variation (since $p/2 \ge 1$), we obtain
\[
\|R^{f(Y), 2}\|_{p/2\text{-var}, [s,t]^2} \le C_f \left(\|\mathbf{X}^2\|_{p/2\text{-var}, [s,t]^2} + \|R^{Y, 3}\|_{p/3\text{-var}, [s,t]^2} + \|Y\|_{p\text{-var}, [s,t]}^2\right),\]
as required.

\section{ESTIMATES FOR SOLUTIONS OF ROUGH DIFFERENTIAL EQUATIONS}

For nonnegative quantities $x$ and $y$, we write $y \lesssim x$ if $y\le Cx$ for some universal constant $C=C(\alpha, T);$ we write $x \vee y$ for the maximum of $x$ and $y$. The symbols $c_1,$ $c_2,\ldots$ denote universal constants that may depend only on $\alpha,$ $T,$ and $f.$

\begin{theorem}\label{thm1}
Let $\mathbf{Y}=(Y, Y', Y'')$ be a strong solution to equation~(\ref{eq7}) with initial condition $Y_0=\xi:\Omega \to \mathbb{R}^n$, and suppose that
$f\in C_{b}^{3}\big(\mathbb{R}^{n},\mathcal{L}(\mathbb{R}^{d},\mathbb{R}^{n})\big)$. Then there exists a deterministic constant $C=C(\alpha, T, \Vert f\Vert_{C^3_b})$ such that $$\Vert Y\Vert_\alpha \le C\cdot (\Vert \mathbf{X}\Vert_\alpha \vee \Vert \mathbf{X}\Vert_\alpha^{1/\alpha}).$$
\end{theorem}

\begin{proof} 
Let $h > 0$ be chosen below. Consider an interval $I = [s, t] \subset [0, T]$ with $|I| \leqslant h$. For $Y_s^{(3)} := (f(Y_s))'' = Df(Y_s)Y_s'' + D^2f(Y_s)(Y_s')^{\otimes 2}$ Proposition~\ref{prop1} gives
\begin{equation}
\begin{aligned}
\|R^{Y,3}_{s,t}\| &= \left\|Y_{s,t} - Y'_s \mathbf{X}^1_{s,t} - Y''_s \mathbf{X}^2_{s,t}\right\| = \left\|\int_s^t f(Y_r) dX_r - Y'_s \mathbf{X}^1_{s,t} - Y''_s \mathbf{X}^2_{s,t}\right\| \leqslant \\
&\leqslant \left\|\int_s^t f(Y_r) dX_r - \sum_{i=0}^{2} Y^{(i+1)}_s X^{i+1}_{s,t}\right\| + \|Y^{(3)}_s \mathbf{X}^3_{s,t}\| \leqslant \\
&\leqslant C\Big(\|\mathbf{X}^1\|_{p\text{-var};I} \|R^{f(Y),3}\|_{p/3\text{-var};I} + \|\mathbf{X}^2\|_{p/2\text{-var};I} \|R^{f(Y),2}\|_{p/2\text{-var};I} + \\
&\quad + \|\mathbf{X}^3\|_{p/3\text{-var};I} \|R^{f(Y),1}\|_{p\text{-var};I}\Big) + \|Y^{(3)}_s \mathbf{X}^3_{s,t}\|.
\end{aligned}
\end{equation}

Since $\|Y_s^{(3)}\|$ is bounded, it follows that
\begin{equation} \label{eq:initial_RfY3}
\begin{aligned}
\|R^{Y,3}\|_{p/3\text{-var};I} \leqslant C\Big(&\|\mathbf{X}^1\|_{p\text{-var};I} \|R^{f(Y),3}\|_{p/3\text{-var};I} + \|\mathbf{X}^2\|_{p/2\text{-var};I} \|R^{f(Y),2}\|_{p/2\text{-var};I} + \\
&+ \|\mathbf{X}^3\|_{p/3\text{-var};I} \|R^{f(Y),1}\|_{p\text{-var};I} + \|\mathbf{X}^3\|_{p/3\text{-var};I}\Big).
\end{aligned}
\end{equation}

Applying Proposition~\ref{prop2} gives
\begin{equation}  \label{eq:RfY1}
\|R^{f(Y),1}\|_{p\text{-var};I} \leqslant C_f \|Y\|_{p\text{-var};I},
\end{equation}
\begin{equation}
\begin{aligned}\label{eq:RfY2}
\|R^{f(Y),2}\|_{p/2\text{-var};I} \leqslant C_f \left(\|\mathbf{X}^2\|_{p/2\text{-var}, [s,t]^2} + \|R^{Y, 3}\|_{p/3\text{-var}, [s,t]^2} + \|Y\|_{p\text{-var}, [s,t]}^2\right),
\end{aligned}
\end{equation}
\begin{equation} \label{eq:RfY3}
\begin{aligned}
\|R^{f(Y),3}\|_{p/3\text{-var};I} \leqslant C_f \Big(&\|Y\|_{p\text{-var};I} \|\mathbf{X}^2\|_{p/2\text{-var};I} + \|Y\|_{p\text{-var};I}^2 \|\mathbf{X}^1\|_{p\text{-var};I} + \\
&+ \|R^{Y,3}\|_{p/3\text{-var};I} (1 + \|\mathbf{X}^1\|_{p\text{-var};I}) + \|\mathbf{X}^2\|_{p/2\text{-var};I} \|\mathbf{X}^1\|_{p\text{-var};I}\Big).
\end{aligned}
\end{equation}

Substituting (\ref{eq:RfY1}), (\ref{eq:RfY2}), and (\ref{eq:RfY3}) into (\ref{eq:initial_RfY3}) gives
\begin{equation}
\begin{aligned}
\|R^{Y,3}\|_{p/3\text{-var};I} \leqslant \overline{C_f}\Big(&\|\mathbf{X}^1\|_{p\text{-var};I} \Big(\|Y\|_{p\text{-var};I} \|\mathbf{X}^2\|_{p/2\text{-var};I} + \|Y\|_{p\text{-var};I}^2 \|\mathbf{X}^1\|_{p\text{-var};I} + \\
&+ \|R^{Y,3}\|_{p/3\text{-var};I} (1 + \|\mathbf{X}^1\|_{p\text{-var};I}) + \|\mathbf{X}^2\|_{p/2\text{-var};I} \|\mathbf{X}^1\|_{p\text{-var};I}\Big) +\\
& +\|\mathbf{X}^2\|_{p/2\text{-var};I}\Big(  \|\mathbf{X}^2\|_{p/2\text{-var}, [s,t]^2} + \|R^{Y, 3}\|_{p/3\text{-var}, [s,t]^2} +\\
&+ \|Y\|_{p\text{-var}, [s,t]}^2\Big) + \|\mathbf{X}^3\|_{p/3\text{-var};I} \|Y\|_{p\text{-var};I} + \|\mathbf{X}^3\|_{p/3\text{-var};I}\Big).
\end{aligned}
\end{equation}

Take \(h = \delta \|\mathbf{X}\|_\alpha^{-1/\alpha}\), where \(\delta\) is a positive constant independent of \(\mathbf{X}\) and \(Y\). We specify the choice of \(\delta < 1\) in the course of the proof. Choose \(\delta\) sufficiently small that
\[\overline{C_f} \bigg(h^\alpha \|X\|_\alpha(1 + \|X\|_\alpha h^{\alpha}) + h^{2\alpha}\|X\|_{\alpha}^2 \bigg) \leqslant \frac{1}{2} \iff \overline{C_f}(\delta^{\alpha}(1 + \delta^{\alpha}) + \delta^{2\alpha}) \leqslant \frac{1}{2},\] and hence
\begin{equation}
\begin{aligned}
\frac{1}{2}\|R^{Y,3}\|_{p/3\text{-var};I} \leqslant \overline{C_f}\Big(&\|\mathbf{X}^1\|_{p\text{-var};I} \Big(\|Y\|_{p\text{-var};I} \|\mathbf{X}^2\|_{p/2\text{-var};I} + \|Y\|_{p\text{-var};I}^2 \|\mathbf{X}^1\|_{p\text{-var};I} + \\
&+ \|\mathbf{X}^2\|_{p/2\text{-var};I} \|\mathbf{X}^1\|_{p\text{-var};I}\Big)  +\|\mathbf{X}^2\|_{p/2\text{-var};I}\Big(\|Y\|_{p\text{-var};I}^2 + \|\mathbf{X}^2\|_{p/2\text{-var};I}\Big) +  \\
&+ \|\mathbf{X}^3\|_{p/3\text{-var};I} \|Y\|_{p\text{-var};I} +\|\mathbf{X}^3\|_{p/3\text{-var};I}\Big).
\end{aligned}
\end{equation}

Expanding the right-hand side and collecting terms gives
\[\|R^{Y,3}\|_{p/3\text{-var};h} \leqslant\] 
\[2\overline{C_f}\Big(\|Y\|_{p\text{-var};h}^2 (\|\mathbf{X}^1\|_{p\text{-var};h}^2 + \|\mathbf{X}^2\|_{p\text{-var}, h}) + \|Y\|_{p\text{-var};h} (\|\mathbf{X}^1\|_{p\text{-var};h}\|\mathbf{X}^2\|_{p\text{-var};h} + \|\mathbf{X}^3\|_{p/3\text{-var};h}) +\]
\[+ \|\mathbf{X}^2\|_{p/2\text{-var};h} \|\mathbf{X}^1\|_{p\text{-var};h}^2 +  \|\mathbf{X}^2\|_{p/2\text{-var};h}^2 + \|\mathbf{X}^3\|_{p/3\text{-var};h}\Big).
\]

Recall the following bound on the $p/i$-variation norm in terms of the $\alpha$-H\"older seminorm, which follows from the definitions:
\[\|\mathbf{X}^i\|_{p/i\text{-var}, [s, t]} = \big(\sup_{\Theta} \sum_{j=0}^{n-1} \|\mathbf{X}^i_{t_j, t_{j+1}}\|^{p/i}\big)^{\frac{i}{p}} \leq \bigg(\sup_{\Theta} \sum_{j=0}^{n-1} \big(\|\mathbf{X}^i\|_{i\alpha, [s, t]}|t_{j+1} - t_j|^{i\alpha}\big)^{p/i}\bigg)^{\frac{i}{p}} \leq\]
\[\leq \bigg(\sup_{\Theta} \sum_{j=0}^{n-1} \big(\|\mathbf{X}\|^i_{\alpha, [s, t]}|t_{j+1} - t_j|^{i\alpha}\big)^{p/i}\bigg)^{\frac{i}{p}} =\|\mathbf{X}\|^i_{\alpha, [s, t]} \bigg(\sup_{\Theta} \sum_{j=0}^{n-1} |t_{j+1} - t_j|\bigg)^{\frac{i}{p}} \leq\]
\[\leq \|\mathbf{X}\|^i_{\alpha, [s, t]} \bigg(\sup_{\Theta} \bigg|\sum_{j=0}^{n-1} (t_{j+1} - t_j)\bigg|\bigg)^{\frac{i}{p}} \leq \|\mathbf{X}\|^i_{\alpha, [s, t]} |t - s|^{i\alpha} \leq \|\mathbf{X}\|^i_{\alpha, h} h^{i\alpha}.\]

Using the estimates $\|\mathbf{X}^k\|_{p/k\text{-var};h} \leqslant \|\mathbf{X}\|^k_\alpha h^{k\alpha}$ for $k = 1, 2, 3$, we obtain
\begin{equation} \label{eq:19}
\begin{aligned}
\|R^{Y,3}\|_{p/3\text{-var};h} \leqslant &c_1 \Big(\|Y\|_{p\text{-var};h}^2  \|\mathbf{X}\|_\alpha^2 h^{2\alpha} +  \|Y\|_{p\text{-var};h} \|\mathbf{X}\|_\alpha^3  h^{3\alpha} + \|\mathbf{X}\|_\alpha^4 h^{4\alpha} + \|\mathbf{X}\|^3_\alpha h^{3\alpha}\Big),
\end{aligned}
\end{equation}
where $c_1$ is a constant depending only on $\overline{C_f}$.

Since $Y_{s,t} = Y'_s \mathbf{X}^1_{s,t} + Y''_s \mathbf{X}^2_{s,t} + R^{Y,3}_{s,t}$, Minkowski's inequality gives
\begin{equation}\label{eq:20}
\begin{aligned}
    \|Y\|_{p\text{-var};h} &\leqslant  c_2 \|\mathbf{X}^1\|_{p\text{-var}, h} + c_2 \|\mathbf{X}^2\|_{p\text{-var}, h} + \|R^{Y,3}\|_{p\text{-var};h} \leq  c_2 \|\mathbf{X}^1\|_{p\text{-var}, h} + c_2 \|\mathbf{X}^2\|_{p\text{-var}, h} + \|R^{Y,3}\|_{p/3\text{-var};h}.
\end{aligned}
\end{equation}

Substituting the bound (\ref{eq:19}) for $\|R^{Y,3}\|_{p/3\text{-var};h}$ into (\ref{eq:20}) gives
\begin{equation}
\begin{aligned}
\|Y\|_{p\text{-var};h} \leqslant &c_2 \|\mathbf{X}\|_\alpha h^\alpha + c_2 \|\mathbf{X}\|_\alpha^2 h^{2\alpha} +  c_1 \big(\|Y\|_{p\text{-var};h}^2 \|\mathbf{X}\|_\alpha^2 h^{2\alpha} + \|Y\|_{p\text{-var};h} \|\mathbf{X}\|_\alpha^3  h^{3\alpha} +  \|\mathbf{X}\|_\alpha^4 h^{4\alpha} + \|\mathbf{X}\|_\alpha^3 h^{3\alpha}\big).
\end{aligned}
\end{equation}

For $h = \delta \|\mathbf{X}\|_\alpha^{-1/\alpha}$ we have $\|\mathbf{X}\|_\alpha h^\alpha = \delta^\alpha$. Hence there exists a constant $C > 0$, depending only on $c_1$ and $c_2$, such that
\begin{equation} \label{eq:Y_final_ineq}
\|Y\|_{p\text{-var};h} \leqslant C \delta^\alpha + c_1 \delta^{3\alpha} \|Y\|_{p\text{-var};h} + c_1 \delta^{2\alpha} \|Y\|_{p\text{-var};h}^2.
\end{equation}

Choose $\delta$ sufficiently small that $c_1 \delta^{3\alpha} \leqslant \frac{1}{2}$. Moving the linear term to the left gives
\[
\frac{1}{2} \|Y\|_{p\text{-var};h} \leqslant C \delta^\alpha + c_1 \delta^{2\alpha} \|Y\|_{p\text{-var};h}^2,
\]
and multiplying by $2$ yields
\begin{equation} \label{eq:Y_quadratic}
\|Y\|_{p\text{-var};h} \leqslant 2 C \delta^\alpha + 2 c_1 \delta^{2\alpha} \|Y\|_{p\text{-var};h}^2.
\end{equation}

We now follow the argument of Hairer and Friz \cite{source17}, using the $p$-variation norm in place of the $\alpha$-H\"older seminorm. Set
\[
\psi_h = 2 c_1 \delta^{2\alpha} \|Y\|_{p\text{-var};h}, \qquad \lambda_h = 4 c_1 C \delta^{3\alpha}.
\]
Multiplying both sides of \eqref{eq:Y_quadratic} by $2c_1\delta^{2\alpha}$ gives
\begin{equation} \label{eq:psi_ineq}
\psi_h \leqslant \lambda_h + \psi_h^2.
\end{equation}

Choose $\delta$ so that $\delta < \big(\frac{1}{16c_1C}\big)^{\frac{1}{3\alpha}}$ also holds. Then $\lambda_h < \frac{1}{4}$, and (\ref{eq:psi_ineq}) implies \[\psi_h \leq \frac{1 - \sqrt{1 - 4\lambda_h}}{2}\quad \mbox{ or } \quad \psi_h \geq \frac{1 + \sqrt{1 - 4\lambda_h}}{2}.\] Our earlier choice of $\delta$ required $\delta < \delta_0$ for a constant $\delta_0$ independent of $\mathbf{X}$ and $Y$. Since $\|Y\|_{p\text{-var}, h} \leq \|Y\|_{p\text{-var}}$, there exists $\delta_1$ (possibly depending on $\mathbf{X}$ and $Y$) such that the first inequality holds for all $\delta < \delta_1$. Let $\delta^*$ be the infimum of all $\delta < \delta_0$ for which the first inequality holds. We have shown that $\delta^* \geq \delta_1 > 0$. Suppose that $\delta^* < \delta_0$. By continuity of $\lambda_h$ in $\delta$, at the value $h^*$ corresponding to $\delta^*$ we have $\psi_h^* = \frac{1}{2}$, contradicting both inequalities above. Hence $\delta^* = \delta_0$, and for all $\delta < \delta_0$ we have $\psi_h < \frac{1}{2}$. Substituting this bound into the right-hand side of \eqref{eq:psi_ineq} gives
\[
\psi_h \leqslant \lambda_h + \frac{1}{2} \psi_h \implies \frac{1}{2} \psi_h \leqslant \lambda_h \implies \psi_h \leqslant 2 \lambda_h.
\]

Returning to the original variables, we obtain
\[
2 c_1 \delta^{2\alpha} \|Y\|_{p\text{-var};h} \leqslant 2 \cdot 4 c_1 C \delta^{3\alpha} = 8 c_1 C \delta^{3\alpha},
\]
and hence
\begin{equation} \label{eq:Y_bound}
\|Y\|_{p\text{-var};h} \leqslant 4 C \delta^\alpha = c_4 \|\mathbf{X}\|_\alpha h^\alpha,
\end{equation}
where $c_4 = 4C$ is a constant. For $|s - t| \leq h$, the definition of $p$-variation also gives
\[\|Y_{s, t}\| = (\|Y_t - Y_s\|^p)^{\frac{1}{p}} \leq \big(\sup_{\Theta_h}\sum_{i=0}^{n-1}\|Y_{t_{i+1}} - Y_{t_i}\|^p\big)^{\frac{1}{p}} = \|Y\|_{p\text{-var}, [s, t]},\]
Thus, by inequality~(\ref{eq:Y_bound}), for $|t - s| \leq h$ we have
\[\|Y_{s, t}\| \leqslant c_4 \|\mathbf{X}\|_\alpha |t- s|^\alpha,\]

Fix $s, t \in [0, T]$ with $s < t$. We show that
\[
\frac{\|Y_{s,t}\|}{|t-s|^\alpha} \leqslant c_4 \|\mathbf{X}\|_\alpha (1 \vee 2h^{\alpha-1}T^{1-\alpha}).
\]

For $|t-s| \leqslant h$ the claim is immediate. Suppose that $|t-s| \geqslant h$. Partition $[s, t]$ at points $t_i$ such that $0 < t_{i+1} - t_i = h$, allowing one subinterval $[t_i, t_{i+1}]$ to have length less than $h$. Then
\[
\|Y_{s,t}\| \leqslant \sum_{i} \|Y_{t_i, t_{i+1}}\| \leqslant c_4 \|\mathbf{X}\|_\alpha h^\alpha \left(1 + \frac{|t-s|}{h}\right) \leqslant\]
\[\leqslant c_4 \|\mathbf{X}\|_\alpha h^{\alpha-1}(h + |t-s|) \leqslant 2c_4 \|\mathbf{X}\|_\alpha h^{\alpha-1}|t-s|.
\]

Consequently,
\[
\frac{\|Y_{s,t}\|}{|t-s|^\alpha} \leqslant 2c_4 \|\mathbf{X}\|_\alpha h^{\alpha-1} |t-s|^{1-\alpha} \leqslant 2c_4 \|\mathbf{X}\|_\alpha h^{\alpha-1} T^{1-\alpha}.
\]

We conclude that
\[
\|Y\|_\alpha \leqslant c_5 \|\mathbf{X}\|_\alpha (1 \vee h^{\alpha-1}) \leqslant c_6 \|\mathbf{X}\|_\alpha (1 \vee \|\mathbf{X}\|_\alpha^{-1+1/\alpha}) = c_6 (\|\mathbf{X}\|_\alpha \vee \|\mathbf{X}\|_\alpha^{1/\alpha}).
\]
This proves the theorem.
\end{proof}

\begin{corollary} \label{cor1} Under the assumptions of Theorem~\ref{thm1}, we have
$$
\Vert Y\Vert_{C^\alpha} \le |\xi|+C(\Vert \mathbf{X}\Vert_\alpha \vee \Vert \mathbf{X}\Vert_\alpha^{1/\alpha}).
$$
\end{corollary}

\begin{proof} We have
$$
\Vert Y\Vert_{C^\alpha} = \max\limits_{t \in [0,T]} |Y_t|+\Vert Y\Vert_\alpha=|Y_{t_1}|+\Vert Y\Vert_\alpha\le |Y_0|+|Y_{0,t_1}|+\Vert Y\Vert_\alpha \le |\xi|+c\Vert Y\Vert_\alpha (T^{\alpha}+1).
$$
The desired inequality follows.
\end{proof}

\begin{corollary}\label{cor2} Suppose that $b \in C^4_b(\mathbb{R}^n, \mathbb{R}^n),$ $g \in C^5_b(\mathbb{R}^n, \mathbb{R}^{n\times n}),$ and $\sigma \in C^4_b(\mathbb{R}^n, \mathbb{R}^{n\times n}).$ Then, for every $q\ge 1$ and every random variable $\xi:\Omega \to \mathbb{R}^n$ such that $\mathbb{E}(|\xi|^q)<\infty,$ the strong solution $Y_t$ to equation~(\ref{eq1}) with initial condition $Y_0=\xi$ satisfies $$\mathbb{E}(\Vert Y\Vert_{C^\alpha}^q) \le 2^{q-1}\mathbb{E}(|\xi|^q) + C$$ for some constant $C=C(\alpha, T, b, g, \sigma, q).$
\end{corollary}

\begin{proof} 
Existence and uniqueness of the strong solution $Y_t$ to equation~(\ref{eq1}) with initial condition $Y_0=\xi$ follow from Proposition~\ref{prop4}. By Proposition~\ref{prop5}, the process $Y_t$ is a strong solution to the Stratonovich equation~(\ref{eq7}). Corollary~\ref{cor1} gives
$$
\mathbb{E}(\Vert Y\Vert_{C^\alpha}^q) \le \mathbb{E}\bigl((|\xi|+C(\Vert \mathbf{X}\Vert_\alpha \vee \Vert \mathbf{X}\Vert_\alpha^{1/\alpha}))^q\bigr)\le 2^{q-1} \mathbb{E}(|\xi|^q) + C \mathbb{E}(\Vert \mathbf{X}\Vert_\alpha^q +\Vert \mathbf{X}\Vert_\alpha^{q/\alpha}).
$$

The claim now follows from the fact that, for every $r \ge 1$, the quantity $C(\alpha,r)=\mathbb{E}(\Vert \mathbf{X}\Vert_\alpha^r)$ is finite \cite[Chapter~15]{source19}.
\end{proof}

\begin{remark}
The restriction $H>\frac{1}{4}$ is essential for the rough path approach: by \cite{source6}, the sequence $\mathbb{X}_m^2,$ $m \in \mathbb{N},$ has no subsequence that converges in probability when $H \le \frac{1}{4}.$
\end{remark}

\begin{center}
		CONFLICT OF INTEREST
	\end{center}
	
	The authors declare that they have no conflict of interest.